\documentclass[11pt,a4paper]{article}

\usepackage[T1]{fontenc}
\usepackage[utf8]{inputenc}
\usepackage{amsmath,amssymb,amsthm,mathtools}
\usepackage[margin=28mm]{geometry}
\usepackage{microtype}
\usepackage[colorlinks=true,linkcolor=blue,citecolor=blue,urlcolor=blue]{hyperref}
\hypersetup{
  pdftitle={Campana points on multihomogeneous diagonal hypersurfaces},
  pdfauthor={Xiaodong Zhao},
  pdfkeywords={m-full integers, Campana points, circle method, hyperbola method}
}

\newtheorem{theorem}{Theorem}[section]
\newtheorem{proposition}[theorem]{Proposition}
\newtheorem{lemma}[theorem]{Lemma}
\newtheorem{corollary}[theorem]{Corollary}
\theoremstyle{remark}
\newtheorem{remark}[theorem]{Remark}
\numberwithin{equation}{section}

\DeclareMathOperator{\Pic}{Pic}
\DeclareMathOperator{\Cl}{Cl}
\DeclareMathOperator{\Sing}{Sing}
\DeclareMathOperator{\Eff}{Eff}
\newcommand{\N}{\mathbb N}
\newcommand{\Z}{\mathbb Z}
\newcommand{\Q}{\mathbb Q}
\newcommand{\R}{\mathbb R}
\newcommand{\PP}{\mathbb P}
\newcommand{\Gm}{\mathbb G_{\mathrm m}}
\newcommand{\ee}{\mathrm e}
\newcommand{\dd}{\,\mathrm d}

\newcommand{\paperauthor}{Xiaodong Zhao}
\newcommand{\paperaffiliation}{Institute of Mathematics, Henan Academy of Sciences,
Zhengzhou, Henan 450046, China}
\newcommand{\paperemail}{zhaoxiaodong@hnas.ac.cn}
\makeatletter
\newcommand{\frontmatterfootnote}[1]{%
  \begingroup
  \renewcommand{\@makefnmark}{}%
  \long\def\@makefntext##1{\parindent=1.5em
    \noindent\hspace*{1.5em}##1}%
  \footnotetext[0]{#1}%
  \endgroup}
\makeatother

\title{Campana points on multihomogeneous diagonal hypersurfaces}
\author{\MakeUppercase{\paperauthor}}
\date{}

\begin{document}
\maketitle
\frontmatterfootnote{%
  }

\begin{abstract}
We count Campana points of a smooth product of projective spaces
that lie on multihomogeneous diagonal hypersurfaces, with the
Campana conditions given by prescribed fullness of their primitive
coordinates.
Under an explicit numerical inequality, we obtain a product-height
asymptotic with a polynomial in the logarithm and a power-saving error.
The main input is a rectangular counting estimate uniform in
coefficients and side-length ratios, proved using established product
Weyl-sum bounds, direct M\"obius inversion and convergent auxiliary sums.
For a common fullness index, a local solubility criterion implies
positivity of the leading coefficient, yielding explicit families
with the predicted growth. We also compute the divisor-class groups
and effective cones of the normal coordinate compactification.
The exponents agree numerically with the log-Fujita and
face-codimension invariants of this model.
\end{abstract}

\section{Introduction}
\subsection{Counting problem and main theorem}

Write $\N=\{1,2,\ldots\}$ and let $\mathcal P$ denote the set of
primes. We use $v_p$ for the $p$-adic valuation and
$\|\mathbf z\|_\infty=\max_h|z_h|$ for the maximum norm.
For an integer $m\ge2$, a nonzero integer $z$ is \emph{$m$-full} if
\[
 v_p(z)\in\{0\}\cup\{m,m+1,\ldots\}
 \qquad(p\in\mathcal P).
\]

Fix integers
\[
 d\ge2,\qquad k\ge1,\qquad n\ge2,\qquad
 2\le m_0\le\cdots\le m_n,
\]
and a vector
$\mathbf a=(a_0,\ldots,a_n)\in(\Z\setminus\{0\})^{n+1}$
with $\gcd(a_0,\ldots,a_n)=1$.
Write $\PP^n$ for projective $n$-space, with a subscript indicating
its base. In the product
$Y=(\PP^n_{\Q})^k$, with homogeneous row coordinates
$\mathbf x_i=(x_{i,0}:\cdots:x_{i,n})$ for $1\le i\le k$, define
\begin{equation}\label{eq:variety}
 P_X(\mathbf x_1,\ldots,\mathbf x_k)
 =\sum_{j=0}^n a_j\prod_{i=1}^k x_{i,j}^{d}\quad\text{and}\quad
 X=\{P_X=0\}\subset Y.
\end{equation}
Let $\mathcal R$ be the set of admissible integral rows:
\[
 \mathcal R=
 \left\{
 \begin{array}{l|l}
 (x_0,\ldots,x_n)\in(\Z\setminus\{0\})^{n+1}
 &
 \begin{array}{l}
 \gcd(x_0,\ldots,x_n)=1,\\
 x_j\text{ is }m_j\text{-full}\quad(0\le j\le n)
 \end{array}
 \end{array}
 \right\}.
\]
Let $L=\mathcal O_Y(1,\ldots,1)|_X$, where $\mathcal O_Y(t_1,\ldots,t_k)$ denotes the line bundle on $Y$
whose degree on the $i$-th $\PP^n$ factor is $t_i$ for each
$1\le i\le k$. For primitive integral representatives, its standard product height is
\[
 H_L(\mathbf x_1,\ldots,\mathbf x_k)
 =\prod_{i=1}^k\|\mathbf x_i\|_\infty.
\]
For a real number $B\ge1$, define
\begin{equation}\label{eq:count}
 N(B)=\frac1{2^k}
 \#\left\{
 \begin{array}{l|l}
 (\mathbf x_1,\ldots,\mathbf x_k)\in\mathcal R^k
 &
 \begin{array}{l}
 P_X(\mathbf x_1,\ldots,\mathbf x_k)=0,\\
 \prod_i\|\mathbf x_i\|_\infty\le B
 \end{array}
 \end{array}
 \right\}.
\end{equation}
The factor $2^{-k}$ accounts for the two primitive representatives
of each projective row.

The Campana points counted here are rational points of $X$ with all coordinates nonzero that satisfy the componentwise conditions determined by the coordinate hyperplanes of the smooth ambient space $Y$. Set
\[
 \mathcal Y=(\PP^n_{\Z})^k,\quad
 \mathcal E_{i,j}=\{x_{i,j}=0\}
 \;(1\le i\le k,\ 0\le j\le n)\quad\text{and}\quad
 \Delta_{\mathcal Y}
 =\sum_{i=1}^k\sum_{j=0}^n
 \left(1-\frac1{m_j}\right)\mathcal E_{i,j}.
\]
The model $\mathcal Y$ is smooth over $\Z$, and its coordinate
boundary has relative simple normal crossings. Write
$(\mathcal Y,\Delta_{\mathcal Y})^\circ(\Z)$ for its Campana
$\Z$-points with all coordinates nonzero, using the componentwise
condition of \cite[Definition~3.4]{PSTVA}. For primitive integral
rows, the local intersection multiplicity with $\mathcal E_{i,j}$
at $p$ is
\[
 v_p(x_{i,j})-\min_{0\le h\le n}v_p(x_{i,h})=v_p(x_{i,j}).
\]
Consequently, the Campana condition is precisely
\[
 v_p(x_{i,j})\in\{0\}\cup\{m_j,m_j+1,\ldots\}
 \qquad(p\in\mathcal P,\ 1\le i\le k,\ 0\le j\le n).
\]
Let $X^\circ$ be the open subset of $X$ on which all coordinates
are nonzero. Then \eqref{eq:count} can equivalently be written as
\[
 N(B)=\#\bigl\{
 \xi\in X^\circ(\Q)\cap
 (\mathcal Y,\Delta_{\mathcal Y})^\circ(\Z):
 H_L(\xi)\le B
 \bigr\}.
\]

For an integer $\nu\ge2$, define
$s_0(\nu)=
 \min\left\{
 2^{\nu-1},
 \frac{\nu(\nu-1)}2+\lfloor\sqrt{2\nu+2}\rfloor
 \right\}.$
Set
\begin{equation*}
 \nu_j=dm_j\quad(0\le j\le n),
 \qquad
 \gamma=\sum_{j=0}^n\frac1{m_j}-d,
\end{equation*}
and assume throughout that
\begin{equation}\label{eq:hypothesis}
 \sum_{j=0}^n\frac1{2s_0(\nu_j)}>1.
\end{equation}
By \cite[Lemma~6]{BalestrieriEtAl},
\begin{equation}\label{eq:numerical}
 2s_0(\nu_j)\ge dm_j(m_j+1),
 \qquad
 s:=\sum_{j=0}^n\frac1{\nu_j}>3,
 \qquad
 \gamma=d(s-1)>0.
\end{equation}

For $1\le\ell\le k$, a coefficient vector
$\mathbf c=(c_0,\ldots,c_n)\in(\Z\setminus\{0\})^{n+1}$,
and side lengths
$\mathbf X=(X_1,\ldots,X_\ell)\in[1,\infty)^\ell$, put
$X_*=\min_iX_i$ and define
\begin{equation}\label{eq:box-count}
 M_{\ell,\mathbf c}(\mathbf X)=
 \#\left\{
 \begin{array}{l|l}
 (\mathbf x_1,\ldots,\mathbf x_\ell)\in\mathcal R^\ell
 &
 \begin{array}{l}
 \|\mathbf x_i\|_\infty\le X_i\quad(1\le i\le\ell),\\
 \displaystyle\sum_{j=0}^n c_j\prod_{i=1}^{\ell}x_{i,j}^{d}=0
 \end{array}
 \end{array}
 \right\}.
\end{equation}

We use $O$ and $\ll$ for bounds up to a constant, $o(1)$ for a
quantity tending to zero, and $\sim$ for asymptotic equivalence.
Constants may depend on
$d,k,n,m_0,\ldots,m_n$ and on explicitly fixed auxiliary exponents;
dependence on varying coefficients and side lengths is displayed.
The vector $\mathbf a$ is fixed. An arbitrarily small positive real
number is denoted by $\varepsilon$, and positive saving exponents
denoted by $\delta$ may be decreased finitely many times.

\begin{theorem}\label{thm:main}
Let $\gamma$ and $M_{k,\mathbf a}(\mathbf X)$ be defined in \eqref{eq:numerical}-\eqref{eq:box-count}. Under \eqref{eq:hypothesis}, the limit
\[
 \mathfrak C=
 \lim_{\min_iX_i\to\infty}
 \frac{M_{k,\mathbf a}(\mathbf X)}{(\prod_iX_i)^\gamma}
\]
exists, independently of the relative side lengths, and is nonnegative.
There are a real number $\eta>0$ and a polynomial $P\in\R[T]$,
where $T$ is an indeterminate, such that
\begin{equation}\label{eq:main}
 N(B)=B^\gamma P(\log B)+O(B^{\gamma-\eta}),
 \qquad
 \deg P\le k-1.
\end{equation}
The coefficient of $T^{k-1}$ is
\begin{equation}\label{eq:leading}
 [T^{k-1}]P(T)=
 \frac{\mathfrak C\,\gamma^{k-1}}{2^k(k-1)!}.
\end{equation}
In particular,
\[
 \mathfrak C>0
 \quad\Longrightarrow\quad
 N(B)\sim
 \frac{\mathfrak C\,\gamma^{k-1}}{2^k(k-1)!}
 B^\gamma(\log B)^{k-1}.
\]
\end{theorem}

The zero polynomial is permitted in \eqref{eq:main}.
The constant $\mathfrak C=\mathfrak C_{k,\mathbf a}$ has the
singular-integral and absolutely convergent series expression
\eqref{eq:C}, with its factors defined in \eqref{eq:J}--\eqref{eq:S}.
The case $k=1$ is \cite[Theorem~1]{BalestrieriEtAl}.
For arbitrary fixed $k$, Proposition~\ref{prop:box} provides the
additional estimate needed here: a rectangular asymptotic uniform
in both the coefficients and the ratios of the side lengths,
with the fullness parameters and row primitivity treated together.
The constants and saving exponents may depend on $k$.

The condition \eqref{eq:hypothesis} is a numerical restriction
on the parameters, not an unproved mean-value assertion. For a
common fullness index it becomes
\begin{equation}\label{eq:equal-range}
 m_0=\cdots=m_n=m
 \quad\Longrightarrow\quad
 n+1>2s_0(dm).
\end{equation}
For example, $d=m=2$ requires $n\ge16$.
This range is more restrictive than $\gamma>0$, the numerical
log-anticanonical ampleness condition computed in
Section~\ref{sec:geometry}. The stronger restriction allows the
established moment estimates to be combined with summable auxiliary weights.

\subsection{A sufficient condition for a positive main term}

For $p\in\mathcal P$, let $\Q_p$ denote the field of $p$-adic numbers.
A solution of a homogeneous equation is called nontrivial if its
coordinate vector is nonzero.

\begin{corollary}\label{cor:positive-uniform}
Assume \eqref{eq:hypothesis} and $m_0=\cdots=m_n=m$.
If the diagonal equation
\begin{equation}\label{eq:positive-germ}
 \sum_{j=0}^n a_jz_j^{dm}=0
\end{equation}
has a nontrivial solution $(z_0,\ldots,z_n)$ over $\R$ and over
$\Q_p$ for every $p\in\mathcal P$, then $\mathfrak C>0$.
Consequently $\deg P=k-1$ and
\begin{equation}\label{eq:positive-main}
 N(B)\sim
 \frac{\mathfrak C\gamma^{k-1}}{2^k(k-1)!}
 B^\gamma(\log B)^{k-1}.
\end{equation}
In particular, these conclusions hold if $\sum_{j=0}^n a_j=0$.
\end{corollary}

This is a sufficient criterion for equal fullness indices; no
converse or general positivity criterion for unequal indices is
claimed. Its proof, at the end of Section~\ref{sec:hyperbola},
uses the pure-power subfamily and the positivity theorem of
Blomer and Br\"udern \cite[Theorem~1.1]{BlomerBruedern}.

For a concrete family, take
\[
 d=2,\qquad m_0=\cdots=m_{17}=2,\quad n=17\quad\text{and}\quad
 a_j=
 \begin{cases}
  1,&0\le j\le8,\\
  -1,&9\le j\le17.
 \end{cases}
\]
Then
\[
 \frac{18}{2s_0(4)}=\frac{18}{16}>1,\qquad \gamma=7
 \qquad\text{and}\qquad\sum_{j=0}^{17}a_j=0.
\]
Thus, for every fixed $k\ge1$, the leading constant is positive and
\begin{equation*}
 N(B)\sim
 \frac{\mathfrak C\,7^{k-1}}{2^k(k-1)!}
 B^7(\log B)^{k-1}.
\end{equation*}

For an example with unequal fullness indices, retain these coefficients
and take
\[
 d=2,\qquad n=17,\qquad
 m_0=\cdots=m_{16}=2,\qquad m_{17}=3.
\]
Then
\[
 \sum_{j=0}^{17}\frac1{2s_0(dm_j)}
 =\frac{17}{16}+\frac1{36}
 =\frac{157}{144}>1,
 \qquad
 \gamma=\frac{17}{2}+\frac13-2=\frac{41}{6}.
\]
Theorem~\ref{thm:main} therefore gives, for every fixed $k\ge1$,
\[
 N(B)=B^{41/6}P(\log B)+O(B^{41/6-\eta}),
 \qquad \deg P\le k-1.
\]
Corollary~\ref{cor:positive-uniform} does not apply to these
unequal indices, so no positivity assertion is made here.

\subsection{Relation to earlier work}

Campana's orbifold framework \cite{Campana} leads to the
Manin-type conjecture of Pieropan, Smeets, Tanimoto and
V\'arilly-Alvarado \cite{PSTVA}. It predicts a height power and a
logarithmic power determined by the boundary and the effective cone,
after removal of suitable accumulating subsets. Our numerical
comparison is given in Section~\ref{sec:geometry}.
Discrepancies involving the proposed leading constant were established
by Shute \cite{ShuteConstant}; a revised constant for wonderful
compactifications is studied in \cite{ChowEtAl}. We compare exponents
on the specified coordinate model, without identifying the leading
constant with an adelic prediction.

As background, let $N_{\mathrm{sqf}}(B)$ count ordered positive
squareful (that is, $2$-full) solutions of $u+v=w$ with
$\gcd(u,v,w)=1$ and $\max(u,v,w)\le B$.
Browning and Van Valckenborgh \cite{BrowningVanValckenborgh}
proved, for an explicit $C_{\mathrm{sqf}}=2.68\ldots$,
\[
 (C_{\mathrm{sqf}}+o(1))B^{1/2}
 \le N_{\mathrm{sqf}}(B)\ll_\varepsilon B^{3/5+\varepsilon},
\]
and conjectured $N_{\mathrm{sqf}}(B)\sim C_{\mathrm{sqf}}B^{1/2}$.
Subsequent bounds are
\[
 N_{\mathrm{sqf}}(B)\ll B^{3/5}(\log B)^9
       \;\text{\cite{ZhaoSquareful}}\quad\text{and}\quad
 N_{\mathrm{sqf}}(B)\ll_\varepsilon B^{3/5-3/1555+\varepsilon}
       \;\text{\cite{HeathBrownSquareful}}.
\]
The latter also holds without primitivity.
Browning and Verzobio \cite{BrowningVerzobio} treat unequal
fullness indices in three summands, obtaining power-saving upper
bounds in a range of log-general-type cases. These low-dimensional
problems motivate the fullness restrictions; the present result
concerns the many-variable range \eqref{eq:hypothesis}.

For squareful points on a hyperplane in $\PP^n$ with $n\ge4$,
Van Valckenborgh \cite{VanValckenborghHyperplanes} obtained a main term of order
$B^{(n-1)/2}$ with a power-saving error and adelic equidistribution.
Browning and Yamagishi \cite{BrowningYamagishi} allowed
coordinate-dependent exponents: the sufficient condition
\[
 \sum_{\substack{0\le i\le n\\i\ne j}}
 \frac1{m_i(m_i+1)}\ge1
 \quad\text{for some }j
\]
gives an asymptotic formula with a power-saving error and
height exponent $\sum_i m_i^{-1}-1$.
Their work also treats mixed Waring problems and thin-set
contributions.

For diagonal hypersurfaces, Balestrieri, Brandes, Kaesberg,
Ortmann, Pieropan and Winter \cite{BalestrieriEtAl} prove the
one-projective-factor case of Theorem~\ref{thm:main} under the
same numerical condition. We use their full-integer parametrisation
and the admissible moments recorded in \cite[\S5]{BalestrieriEtAl},
which incorporate \cite[Corollary~14.8]{WooleyVMVT}.

Without fullness restrictions, Blomer and Br\"udern
\cite[Theorem~1.1]{BlomerBruedern} already count points on the
same multihomogeneous diagonal hypersurfaces. Their theorem gives
a full polynomial in the logarithm, a power-saving error and a
local criterion for positivity. Their product Weyl-sum estimates
and hyperbola theorem are the analytic tools used below.
Kim and Wang \cite{KimWang} extend this framework to systems of
multihomogeneous diagonal equations and establish coefficient-uniform
box estimates, again without fullness restrictions.
Zhao \cite{ZhaoMultiprojective} treats ordinary rational points on
multiprojective diagonal hypersurfaces with possibly different
degrees in the projective factors. The present contribution is
the simultaneous treatment of coordinate-dependent fullness
conditions, row primitivity and varying coefficients.

Pieropan and Schindler \cite{PieropanSchindlerToric} develop a
hyperbola method adapted to toric heights. Their application to
Campana points on diagonal complete intersections
\cite[Theorem~1.3]{PieropanSchindlerSubvarieties} uses diagonal
equations in Cox variables of a common divisor class.
For $Y=(\PP^n)^k$, the Cox ring is the polynomial ring in the
coordinates $x_{i,j}$, graded by the hyperplane class of the
$i$-th factor. If $k\ge2$, each monomial in \eqref{eq:variety}
contains variables from several such classes, rather than a
pure power of one Cox variable. Thus their diagonal theorem
does not directly apply in these coordinates.

After the full-integer parametrisation, the column degrees are
$\nu_j=dm_j$, while the coefficients vary with both the
auxiliary parameters and any fixed projective rows.
A fixed-coefficient asymptotic alone does not control the sum
of the resulting errors. The strict inequality in
\eqref{eq:hypothesis} allows H\"older exponents
$\sigma_j>2s_0(\nu_j)$ with $\sum_j\sigma_j^{-1}=1$.
The corresponding weights satisfy
\[
 \lambda_j=\frac1{m_j}-\frac d{\sigma_j}>
 \frac1{m_j+1},
\]
which is the summability condition in Lemma~\ref{lem:euler}.
Its modulus-dependent estimate also controls the interaction
between the auxiliary parameters and the arc denominator.
Proposition~\ref{prop:box} combines these bounds in a rectangular
estimate uniform in the coefficients and side-length ratios.
This uniformity permits rows to be fixed before applying
the existing hyperbola theorem.

Sections~\ref{sec:sieve} and~\ref{sec:boxes} prove the rectangular
estimate. Section~\ref{sec:hyperbola} deduces
Theorem~\ref{thm:main} and proves Corollary~\ref{cor:positive-uniform}.
Section~\ref{sec:geometry} computes the invariants of the
coordinate compactification and specifies the scope of the
Campana--Manin comparison.

\section{A direct sieve and the analytic inputs}\label{sec:sieve}

\subsection{M\"obius inversion}

Let $\mu$ denote the M\"obius function.
The standard parametrisation
\cite[\S4.3]{BalestrieriEtAl} is
\begin{equation*}
 \begin{gathered}
 x=u^m\prod_{h=1}^{m-1}v_h^{m+h},
 \qquad u,v_1,\ldots,v_{m-1}\in\N,\\
 \mu^2(v_h)=1\quad(1\le h<m),
 \qquad
 \gcd(v_h,v_{h'})=1\quad(1\le h\ne h'<m).
 \end{gathered}
\end{equation*}
Every positive $m$-full integer has exactly one such representation.

Fix $\ell$, $\mathbf c$, and $\mathbf X$ as in
\eqref{eq:box-count}. Let $\mathbf r=(r_1,\ldots,r_\ell)$ have
squarefree positive entries. Let
\[
 \mathbf v=(v_{i,j,h})_{
 1\le i\le\ell,\ 0\le j\le n,\ 1\le h<m_j}
\]
have squarefree positive entries, pairwise coprime as $h$ varies
with $(i,j)$ fixed. Write $\sum^*_{\mathbf r,\mathbf v}$ for
summation over exactly these conditions, and define
\begin{equation}\label{eq:g}
 \mu(\mathbf r)=\prod_{i=1}^{\ell}\mu(r_i),
 \quad
 w_{i,j}=\prod_{h=1}^{m_j-1}v_{i,j,h}^{m_j+h}\quad\text{and}\quad
 g_{i,j}=w_{i,j}
 \left(\frac{r_i}{\gcd(r_i,w_{i,j})}\right)^{m_j}.
\end{equation}
For the canonical coordinate $x_{i,j}=u_{i,j}^{m_j}w_{i,j}$,
squarefreeness of $r_i$ gives
\begin{equation}\label{eq:mobius}
 r_i\mid x_{i,j}
 \iff
 \frac{r_i}{\gcd(r_i,w_{i,j})}\mid u_{i,j}\quad\text{and}\quad
 \mathbf1_{\gcd(x_{i,0},\ldots,x_{i,n})=1}
 =
 \sum_{r_i\mid x_{i,0},\,\ldots,\,r_i\mid x_{i,n}}\mu(r_i).
\end{equation}
Here $\mathbf1_E$ is the indicator of a condition $E$.
In each divisor-sum term, replacing $u_{i,j}$ by
$r_i u_{i,j}/\gcd(r_i,w_{i,j})$ gives
$x_{i,j}=g_{i,j}u_{i,j}^{m_j}$.
The squarefree and coprimality conditions on $\mathbf v$ are unchanged.

\begin{lemma}\label{lem:euler}
Let $\lambda_j>1/(m_j+1)$ be real numbers for $0\le j\le n$.
There is $\delta>0$ such that, for every real $Z\ge1$,
\begin{equation}\label{eq:euler}
 \sum_{\mathbf r,\mathbf v}^{*}
 \prod_{i,j}g_{i,j}^{-\lambda_j}\ll1
\qquad\text{and}\qquad
 \sum_{\substack{\mathbf r,\mathbf v\\\max_{i,j}g_{i,j}>Z}}^{*}
 \prod_{i,j}g_{i,j}^{-\lambda_j}\ll Z^{-\delta}.
\end{equation}
Moreover, there is a structural constant $\theta_0>0$ such that,
for every integer $q\ge1$,
every real $\varepsilon>0$, every $0\le\theta\le\theta_0$,
and every fixed pair $(i_0,j_0)$,
\begin{equation}\label{eq:modulus-euler}
 \sum_{\mathbf r,\mathbf v}^{*}
 g_{i_0,j_0}^{\theta}
 \prod_{i,j}
 \left(
 g_{i,j}^{-1/m_j}\gcd(q,g_{i,j}^{d})^{1/\nu_j}
 \right)
 \ll_\varepsilon q^{2m_n\theta+\varepsilon}.
\end{equation}
The constants and the saving in \eqref{eq:euler} may depend on
$(\lambda_0,\ldots,\lambda_n)$; those in
\eqref{eq:modulus-euler} are uniform for $0\le\theta\le\theta_0$.
\end{lemma}

\begin{proof}
For one row, the local factor at $p$ in the first sum is
\begin{equation*}
 \prod_{j=0}^n
 \left(1+\sum_{h=1}^{m_j-1}p^{-(m_j+h)\lambda_j}\right)
+
 \prod_{j=0}^n
 \left(
 p^{-m_j\lambda_j}
 +\sum_{h=1}^{m_j-1}p^{-(m_j+h)\lambda_j}
 \right).
\end{equation*}
The two products correspond to $p\nmid r_i$ and $p\mid r_i$.
Since
\[
 \min_j(m_j+1)\lambda_j>1,
 \qquad
 \sum_{j=0}^n m_j\lambda_j>
 \sum_{j=0}^n\frac{m_j}{m_j+1}>1,
\]
the local factor is $1+O(p^{-1-\delta})$ for some $\delta>0$.
The rows are independent. Decreasing one $\lambda_j$ slightly
preserves both strict inequalities, so
$\mathbf1_{g_{i,j}>Z}\le Z^{-\delta}g_{i,j}^{\delta}$
proves the second estimate in \eqref{eq:euler}, after reducing
$\delta$ and summing over the finitely many pairs $(i,j)$.

For \eqref{eq:modulus-euler}, choose $\theta_0>0$ sufficiently small.
At $p\nmid q$, the preceding convergence applies with
$\lambda_j=1/m_j$ and one exponent decreased by at most $\theta_0$.
At $p\mid q$, put $e=v_p(g_{i,j})$. Formula \eqref{eq:g} gives
\[
 e\in\{0,m_j,m_j+1,\ldots,2m_j-1\}\qquad\text{and}\qquad
 p^{-e/m_j+\min\{v_p(q),de\}/\nu_j}\le1.
\]
There are only finitely many local choices, in terms of the fixed
parameters. The extra factor costs at most $p^{2m_n\theta}$.
For any fixed constant $C_0\ge1$, we have
$\prod_{p\mid q}C_0\ll_\varepsilon q^\varepsilon.$
Multiplication of the local bounds proves
\eqref{eq:modulus-euler}.
\end{proof}

\subsection{Product Weyl sums}

For $t\in\R$, put $\ee(t)=\exp(2\pi\sqrt{-1}\,t)$.
The symbols $\alpha$ and $\beta$ are used only for the circle-method
frequency and its displacement:
$\alpha=a/q+\beta$, where $a\in\Z$, $q\in\N$ and $\gcd(a,q)=1$.
Let $\R/\Z$ be the circle of real numbers modulo integers, and put
\[
 |t|_{\R/\Z}=\min_{b\in\Z}|t-b|.
\]
For an integer $\nu\ge2$, a frequency $\alpha\in\R/\Z$,
real numbers $U_i\ge1$, and
$\mathbf U=(U_1,\ldots,U_\ell)$, define
\[
 f_\nu(\alpha;\mathbf U)=
 \sum_{\substack{u_i\in\N\\u_i\le U_i\ (1\le i\le\ell)}}
 \ee\!\left(\alpha\prod_{i=1}^{\ell}u_i^\nu\right),
 \qquad
 U=\prod_{i=1}^{\ell}U_i,
 \qquad
 U_*=\min_iU_i.
\]
For real $R\ge1$, define the arcs below, with $q$ ranging over
positive integers and $a$ over reduced residue classes:
\[
 \mathfrak M_\nu(R;U)=
 \bigcup_{\substack{1\le q\le R\\a\bmod q,\ \gcd(a,q)=1}}
 \left\{
 \alpha\in\R/\Z:
 |\alpha-a/q|_{\R/\Z}\le\frac{R}{qU^\nu}
 \right\}.
\]

For an integer $q\ge1$ and an integer $b$, define the normalized
complete sum, and for real $t$ define the oscillatory integral, by
\begin{equation*}
 \mathcal T_{\ell,\nu}(q,b)
 =q^{-\ell}
 \sum_{z_1,\ldots,z_\ell\bmod q}
 \ee\!\left(\frac{b\prod_i z_i^\nu}{q}\right)\quad\text{and}\quad
 \mathcal V_{\ell,\nu}(t)
 =\int_{[0,1]^\ell}
 \ee\!\left(t\prod_i y_i^\nu\right)
 \dd y_1\cdots\dd y_\ell.
\end{equation*}

By \cite[\S5]{BalestrieriEtAl}, using the classical Hua bound and
\cite[Corollary~14.8]{WooleyVMVT},
\begin{equation}\label{eq:classical-moment}
 \int_0^1\left|\sum_{1\le u\le U}\ee(\alpha u^\nu)\right|^{2s_0(\nu)}
 \dd\alpha\ll_\varepsilon U^{2s_0(\nu)-\nu+\varepsilon}.
\end{equation}
Thus the least admissible even moment in
\cite[(1.3)]{BlomerBruedern} is at most $2s_0(\nu)$.
\begin{proposition}\label{prop:weyl-inputs}
Fix integers $\ell\ge1$ and $\nu\ge2$. With the notation above,
the following estimates hold for every
$\mathbf U\in[1,\infty)^\ell$.
For every real $\sigma>2s_0(\nu)$ and $\varepsilon>0$,
every integer $q\ge1$, every integer $b$, and every real $t$,
one has
\begin{align}
 \int_0^1|f_\nu(\alpha;\mathbf U)|^\sigma\dd\alpha
 &\ll_\sigma U^{\sigma-\nu},
 \label{eq:moment}\\
 |\mathcal T_{\ell,\nu}(q,b)|
 &\ll_\varepsilon
 q^{-1/\nu+\varepsilon}\gcd(q,b)^{1/\nu},
 \label{eq:complete}\\
 |\mathcal V_{\ell,\nu}(t)|
 &\ll
 (1+|t|)^{-1/\nu}
 (1+\log(2+|t|))^{\ell-1}.
 \label{eq:integral-decay}
\end{align}
For a nonzero integer $b$, an integer $a$ coprime to $q$,
and real $\beta$, one has, for $q\le U_*$,
\begin{equation}\label{eq:major-input}
 f_\nu\bigl(b(a/q+\beta);\mathbf U\bigr)
 =
 U \mathcal T_{\ell,\nu}(q,ab)\mathcal V_{\ell,\nu}(b\beta U^\nu)
+
 O\!\left(
 U\frac q{U_*}(1+|b\beta|U^\nu)^\ell
 \right).
\end{equation}
Finally, for an integer $A\ge1$, put
\[
 \omega=(8\ell\nu)^{-8},\qquad
 R=U_*^{\ell\omega/A}\le U^{\omega/A}\le U^{1/(\ell\nu)}.
\]
There is a number $\rho>0$, depending only on $\ell,\nu$, such that
\begin{equation}\label{eq:weyl}
 \sup_{\alpha\notin\mathfrak M_\nu(R;U)}
 |f_\nu(\alpha;\mathbf U)|
 \ll_{\ell,\nu,A}
 U^{1-\rho}+UR^{-1/(5\ell\nu)}.
\end{equation}
The implied constants may depend on $\ell,\nu$ and on the
displayed auxiliary exponents, but are independent of the
relative sizes of the $U_i$.
\end{proposition}

\begin{proof}
In \cite[\S3]{BlomerBruedern}, take $k=\ell$, $d=\nu$ and
$\mathbf X=\mathbf U$. Their product $P$ is our $U$,
their normalized complete sum $q^{-\ell}S(q,b)$ is
$\mathcal T_{\ell,\nu}(q,b)$, and their integral $V_\ell(t)$ is
$\mathcal V_{\ell,\nu}(t)$.
The variables may be relabelled so that
$U_1\ge\cdots\ge U_\ell=U_*$; this can be done separately
for each application.

Equation \eqref{eq:classical-moment} and
\cite[Lemma~3.8]{BlomerBruedern} give \eqref{eq:moment}.
Lemmas~3.3--3.4 of that paper give
\eqref{eq:complete} and \eqref{eq:integral-decay}.
For the former, reduce $b/q$ when $\gcd(q,b)>1$.

For the major-arc formula, the error factor in
\cite[(3.3)]{BlomerBruedern} satisfies, when $q\le U_*$,
\[
 E(q,\mathbf U)
 =q^\ell+\sum_{r=1}^{\ell-1}q^{\ell-r}\prod_{i=1}^rU_i
 \le U\sum_{h=1}^{\ell}\left(\frac q{U_*}\right)^h
 \le \ell U\frac q{U_*}.
\]
Applying \cite[Lemma~3.2]{BlomerBruedern} with numerator $ab$
and displacement $b\beta$, and scaling the integral, proves
\eqref{eq:major-input}.
Finally, \cite[Lemmas~3.6--3.7]{BlomerBruedern}, with their
integer parameter $s$ equal to $A$, give \eqref{eq:weyl}.
\end{proof}

\section{Uniform counting in rectangular boxes}\label{sec:boxes}

\begin{proposition}\label{prop:box}
There exist $\delta>0$ and $D\ge0$, depending only on
$d,k,n,m_0,\ldots,m_n$, such that, uniformly in
$1\le\ell\le k$, $\mathbf c$, and $\mathbf X$,
\begin{equation}\label{eq:box}
 M_{\ell,\mathbf c}(\mathbf X)
 =
 \mathfrak C_{\ell,\mathbf c}
 \left(\prod_{i=1}^{\ell}X_i\right)^\gamma
+
 O\!\left(
 (1+\|\mathbf c\|_\infty)^D
 \left(\prod_{i=1}^{\ell}X_i\right)^\gamma
 (\min_iX_i)^{-\delta}
 \right),
\end{equation}
where $0\le\mathfrak C_{\ell,\mathbf c}\ll1$.
\end{proposition}

If the coefficients vary with the side lengths, the error in
\eqref{eq:box}, divided by $(\prod_iX_i)^\gamma$, tends to zero
whenever
\[
 (1+\|\mathbf c\|_\infty)^D X_*^{-\delta}\longrightarrow0.
\]
This is an absolute error estimate on the natural scale;
a relative error estimate also requires control of the size
of $\mathfrak C_{\ell,\mathbf c}$.

\begin{proof}
Fix $\ell$. All auxiliary exponents in this proof are chosen in
terms of $d,k,n,m_0,\ldots,m_n$, independently of $\mathbf c$ and
$\mathbf X$. The argument proceeds from weighted truncation to
minor-arc and major-arc estimates, then to unrestricted coefficients.
Write
\[
 \mathcal B=\prod_{i=1}^{\ell}X_i,
 \qquad
 X_*=\min_iX_i.
\]
Let $M^+_{\ell,\mathbf c}(\mathbf X)$ be the count
\eqref{eq:box-count} with every coordinate positive.
For the sieve data in \eqref{eq:g}, put
\[
 G_j=\prod_{i=1}^{\ell}g_{i,j},
 \qquad
 U_{i,j}=(X_i/g_{i,j})^{1/m_j},
 \qquad
 U_j=\prod_{i=1}^{\ell}U_{i,j},
\]
and, when all $g_{i,j}\le X_i$, define
\[
 S_j(\alpha)=
 f_{\nu_j}\!\left(
 \alpha c_jG_j^d;(U_{1,j},\ldots,U_{\ell,j})
 \right).
\]
In particular,
\begin{equation}\label{eq:matched}
 U_j=\mathcal B^{1/m_j}G_j^{-1/m_j},
 \qquad
 G_j^dU_j^{\nu_j}=\mathcal B^d.
\end{equation}
M\"obius inversion \eqref{eq:mobius} and orthogonality give the
finite identity
\begin{equation}\label{eq:orthogonality}
 M^+_{\ell,\mathbf c}(\mathbf X)
 =
 \sum_{\substack{\mathbf r,\mathbf v\\
                  g_{i,j}\le X_i\ \forall i,j}}^*
 \mu(\mathbf r)
 \int_0^1\prod_{j=0}^nS_j(\alpha)\dd\alpha.
\end{equation}

By \eqref{eq:hypothesis}, choose real numbers
\[
 \sigma_j>2s_0(\nu_j),
 \qquad
 \sum_{j=0}^n\sigma_j^{-1}=1,
 \qquad
 \lambda_j=\frac1{m_j}-\frac d{\sigma_j}>
 \frac1{m_j+1}.
\]
The last inequality follows from \eqref{eq:numerical}.
Fix also a real number
$2s_0(\nu_n)<\widehat\sigma_n<\sigma_n$ for the later interpolation.
These choices remain fixed throughout the proof.
For a function $f$ on $[0,1]$, write
\[
 \|f\|_\sigma=
 \left(\int_0^1|f(\alpha)|^\sigma\dd\alpha\right)^{1/\sigma}.
\]
Multiplication of $\alpha$ by the nonzero integer $c_jG_j^d$
preserves its full-period integral. Therefore \eqref{eq:moment}
gives
\begin{equation}\label{eq:weighted-moment}
 \|S_j\|_{\sigma_j}
 \ll
 \mathcal B^{1/m_j-d/\sigma_j}G_j^{-\lambda_j}.
\end{equation}
H\"older's inequality and Lemma~\ref{lem:euler} imply
\begin{align}
 M^+_{\ell,\mathbf c}(\mathbf X)
 &\ll \mathcal B^\gamma,
 \label{eq:global}\\
 \sum_{\substack{\mathbf r,\mathbf v\\
 g_{i,j}\le X_i,\ \max g_{i,j}>Z}}^*
 \int_0^1\prod_j|S_j(\alpha)|\dd\alpha
 &\ll \mathcal B^\gamma Z^{-\delta}.
 \label{eq:truncation}
\end{align}
The constants in these estimates are independent of $\mathbf c$.

Choose a sufficiently small fixed real number $\iota>0$ such that
\begin{equation}\label{eq:xi}
 \begin{gathered}
 (1+\ell d)\iota^2<\frac{\iota}{2},
 \qquad
 (\ell+3)\iota+\ell\iota^2<\frac{1-\iota^2}{m_n},
 \qquad
 3\iota<d.
 \end{gathered}
\end{equation}
Put
\[
 \begin{gathered}
 Z=X_*^{\iota^2},
 \qquad Q=X_*^\iota,\\
 \mathfrak M=
 \bigcup_{\substack{1\le q\le Q\\a\bmod q,\ \gcd(a,q)=1}}
 \left\{
 \alpha\in\R/\Z:
 |\alpha-a/q|_{\R/\Z}\le\frac{Q}{q\mathcal B^d}
 \right\},
 \qquad
 \mathfrak m=(\R/\Z)\setminus\mathfrak M.
 \end{gathered}
\]
Initially assume
\begin{equation}\label{eq:small-coefficients}
 1+\|\mathbf c\|_\infty\le X_*^{\iota^2}.
\end{equation}
We restrict \eqref{eq:orthogonality} to $g_{i,j}\le Z$ using
\eqref{eq:truncation}. On this region,
\begin{equation}\label{eq:shortest}
 (X_*/Z)^{1/m_j}
 \le\min_iU_{i,j}\le X_*^{1/m_j},
 \qquad
 Q\le\min_iU_{i,j}.
\end{equation}

In \eqref{eq:weyl}, take $\nu=\nu_n$ and choose the integer $A$
so large that
$\frac{\ell(8\ell\nu_n)^{-8}}{Am_n}<\frac{\iota}{2}.$
For each fixed sieve tuple, put
$R=(\min_iU_{i,n})^{\ell(8\ell\nu_n)^{-8}/A}.$
If
$\alpha c_nG_n^d\in\mathfrak M_{\nu_n}(R;U_n)$,
then, after choosing real representatives, there are coprime
integers $a,q$ with $1\le q\le R$ such that
\[
 |qc_nG_n^d\alpha-a|
 \le RU_n^{-\nu_n}
 =RG_n^d\mathcal B^{-d}.
\]
Reduction of this fraction gives a rational approximation to
$\alpha$ with denominator at most $R|c_n|G_n^d$ and
denominator-weighted error at most $RG_n^d\mathcal B^{-d}$. Since
\[
 R|c_n|G_n^d
 \le
 X_*^{\ell(8\ell\nu_n)^{-8}/(Am_n)+(1+\ell d)\iota^2}
 \le Q,
\]
it follows that $\alpha\in\mathfrak M$.
Hence \eqref{eq:weyl}, \eqref{eq:matched}, and
\eqref{eq:shortest} give, after decreasing $\rho>0$ if necessary,
\begin{equation*}
 \sup_{\alpha\in\mathfrak m}|S_n(\alpha)|
 \ll U_nX_*^{-\rho}
 =
 \mathcal B^{1/m_n}G_n^{-1/m_n}X_*^{-\rho}.
\end{equation*}
Indeed,
\[
 U_n\ge X_*^{\ell(1-\iota^2)/m_n},
 \qquad
 R\ge
 X_*^{(1-\iota^2)\ell(8\ell\nu_n)^{-8}/(Am_n)},
\]
so both terms in \eqref{eq:weyl} save a fixed power of $X_*$.

Interpolation with the moment of order $\widehat\sigma_n$ gives
\[
 \left(
 \int_{\mathfrak m}|S_n|^{\sigma_n}\dd\alpha
 \right)^{1/\sigma_n}
 \le
 \left(\sup_{\mathfrak m}|S_n|\right)^{
 1-\widehat\sigma_n/\sigma_n}
 \|S_n\|_{\widehat\sigma_n}^{\widehat\sigma_n/\sigma_n}
 \ll
 \mathcal B^{1/m_n-d/\sigma_n}G_n^{-\lambda_n}
 X_*^{-\rho(1-\widehat\sigma_n/\sigma_n)}.
\]
Together with \eqref{eq:weighted-moment} and \eqref{eq:euler},
this proves
\begin{equation}\label{eq:minor-total}
 \sum_{\substack{\mathbf r,\mathbf v\\
                 \max g_{i,j}\le Z}}^*
 \int_{\mathfrak m}\prod_j|S_j(\alpha)|\dd\alpha
 \ll \mathcal B^\gamma X_*^{-\delta}
\end{equation}
for a fixed $\delta>0$.

Define
\begin{align}
 \mathfrak J_{\ell,\mathbf c}
 &=
 \int_{\R}
 \prod_{j=0}^n\mathcal V_{\ell,\nu_j}(c_jt)\dd t,
 \label{eq:J}\\
 \mathfrak S_{\ell,\mathbf c}
 &=
 \sum_{\mathbf r,\mathbf v}^*\mu(\mathbf r)
 \sum_{q=1}^{\infty}
 \sum_{\substack{a\bmod q\\\gcd(a,q)=1}}
 \prod_{j=0}^n
 \left(
 G_j^{-1/m_j}
 \mathcal T_{\ell,\nu_j}(q,ac_jG_j^d)
 \right).
 \label{eq:S}
\end{align}
Both expressions converge absolutely. Indeed,
\eqref{eq:complete} and
\[
 \gcd(q,c_jG_j^d)
 \le
 \gcd(q,c_j)
 \prod_{i=1}^{\ell}\gcd(q,g_{i,j}^d)
\]
give, by \eqref{eq:modulus-euler} with $\theta=0$ and after
rescaling $\varepsilon$, the absolute modulus bound
\begin{equation}\label{eq:q-bound}
 \sum_{\mathbf r,\mathbf v}^*
 \sum_{\substack{a\bmod q\\\gcd(a,q)=1}}
 \prod_j
 G_j^{-1/m_j}
 |\mathcal T_{\ell,\nu_j}(q,ac_jG_j^d)|
\ll_\varepsilon
 (1+\|\mathbf c\|_\infty)^s q^{1-s+\varepsilon}.
\end{equation}
For $0<\varepsilon<\min\{s-2,1/\nu_n\}$,
\eqref{eq:integral-decay} also gives, uniformly in the nonzero
integral $c_j$,
\begin{equation}\label{eq:t-bound}
 \prod_j|\mathcal V_{\ell,\nu_j}(c_jt)|
 \ll_\varepsilon(1+|t|)^{-s+\varepsilon}.
\end{equation}
Here $|c_j|\ge1$: absorb the logarithm in
\eqref{eq:integral-decay} into a sufficiently small positive power,
then use $1+|c_jt|\ge1+|t|$.
Since $s>3$, both absolute majorants are integrable or summable.

Let $\mathfrak S_{\ell,\mathbf c}(Z)$ denote \eqref{eq:S}
restricted by $\max g_{i,j}\le Z$. Fix
\[
 0<\theta\le\theta_0,\qquad
 2m_n\theta<s-2,\qquad
 0<\varepsilon<
 \min\{1/\nu_n,s-2-2m_n\theta\}.
\]
All preceding estimates remain valid with this choice of
$\varepsilon$; individual epsilon losses are first divided by
the fixed number of factors in the relevant product.
Inserting $Z^{-\theta}g_{i_0,j_0}^{\theta}$ and using
\eqref{eq:modulus-euler} gives
\[
 \begin{aligned}
 |\mathfrak S_{\ell,\mathbf c}
 -\mathfrak S_{\ell,\mathbf c}(Z)|
 &\ll_\varepsilon
 (1+\|\mathbf c\|_\infty)^s Z^{-\theta}
 \sum_{q=1}^{\infty}
 q^{1-s+2m_n\theta+\varepsilon}.
 \end{aligned}
\]
Consequently, after choosing $\varepsilon$ smaller,
\begin{equation}\label{eq:S-tail}
 \mathfrak S_{\ell,\mathbf c}(Z)
 =
 \mathfrak S_{\ell,\mathbf c}
 +O\!\left(
 (1+\|\mathbf c\|_\infty)^sZ^{-\theta}
 \right).
\end{equation}

For sufficiently large $X_*$, \eqref{eq:xi} gives
$2Q^2<\mathcal B^d$, so the arcs in $\mathfrak M$ are disjoint.
On the arc $\alpha=a/q+\beta$, put $t=\beta\mathcal B^d$.
Equations \eqref{eq:major-input} and \eqref{eq:matched} give
\begin{equation}\label{eq:major-fixed}
 S_j(a/q+\beta)
 =
 U_j\left\{
 \mathcal T_{\ell,\nu_j}(q,ac_jG_j^d)\mathcal V_{\ell,\nu_j}(c_jt)
 +O(E_j)
 \right\},
\end{equation}
where the following bound is independent of the sieve tuple:
\[
 E_j=
 QX_*^{-1/m_j}Z^{1/m_j}
 (1+\|\mathbf c\|_\infty Q)^\ell.
\]
By \eqref{eq:xi} and \eqref{eq:small-coefficients},
\begin{equation}\label{eq:E-small}
 Q^2E_j
 \ll
 X_*^{(\ell+3)\iota+\ell\iota^2-(1-\iota^2)/m_j}
 \ll X_*^{-\delta}.
\end{equation}
Both normalized main factors in \eqref{eq:major-fixed} have
absolute value at most $1$. Writing $\operatorname{meas}$ for
Lebesgue measure, we have
\[
 \operatorname{meas}(\mathfrak M)\ll Q^2\mathcal B^{-d},
 \qquad
 \prod_jU_j=
 \mathcal B^{\gamma+d}\prod_{i,j}g_{i,j}^{-1/m_j}.
\]
For a nonempty set $I\subseteq\{0,\ldots,n\}$ of error columns,
the corresponding product term is at most
\[
 \mathcal B^\gamma Q^2
 \prod_{j\in I}E_j
 \sum_{\mathbf r,\mathbf v}^*
 \prod_{i,j}g_{i,j}^{-1/m_j}
 \ll \mathcal B^\gamma X_*^{-\delta},
\]
Here \eqref{eq:E-small} bounds one factor and
$E_j\ll1$ bounds the others.

The remaining main term, divided by $\mathcal B^\gamma$, is
\[
 \sum_{\substack{\mathbf r,\mathbf v\\
                  \max g_{i,j}\le Z}}^*
 \mu(\mathbf r)
 \sum_{q\le Q}
 \sum_{\substack{a\bmod q\\\gcd(a,q)=1}}
 \prod_jG_j^{-1/m_j}
 \mathcal T_{\ell,\nu_j}(q,ac_jG_j^d)
 \int_{|t|\le Q/q}
 \prod_j\mathcal V_{\ell,\nu_j}(c_jt)\dd t.
\]
The cutoff $|t|\le Q/q$ must be completed together with the
modulus sum. By \eqref{eq:q-bound}--\eqref{eq:t-bound},
the two errors are bounded by a constant times
$(1+\|\mathbf c\|_\infty)^s$ times
\[
 \begin{aligned}
 \sum_{q>Q}q^{1-s+\varepsilon}
 &\ll Q^{2-s+\varepsilon},\\
 \sum_{q\le Q}q^{1-s+\varepsilon}
 \int_{|t|>Q/q}(1+|t|)^{-s+\varepsilon}\dd t
 &\ll
 Q^{1-s+\varepsilon}\sum_{q\le Q}1
 \ll Q^{2-s+\varepsilon}.
 \end{aligned}
\]
The bounds also apply to restricted auxiliary sums.
Fubini--Tonelli and \eqref{eq:S-tail} therefore give
\[
 M^+_{\ell,\mathbf c}(\mathbf X)
 =
 \mathcal B^\gamma
 \mathfrak J_{\ell,\mathbf c}\mathfrak S_{\ell,\mathbf c}+
 O\!\left(
 (1+\|\mathbf c\|_\infty)^s
 \mathcal B^\gamma X_*^{-\delta}
 \right)
\]
under \eqref{eq:small-coefficients}.
Here $\delta>0$ is chosen only after the H\"older exponents,
$\iota$, $A$, $\theta$ and $\varepsilon$ have been fixed.
It may be any sufficiently small number below the saving in
$X_*$ obtained from \eqref{eq:truncation} by substituting
$Z=X_*^{\iota^2}$, the savings in \eqref{eq:minor-total} and
\eqref{eq:E-small}, and the numbers $\iota^2\theta$ and
$\iota(s-2-\varepsilon)$. In particular, $\delta$ is independent
of the coefficients and side lengths.

For fixed $\mathbf c$, let $X_1=\cdots=X_\ell$ tend to infinity.
The preceding formula and \eqref{eq:global} show that
\[
 0\le
 \mathfrak J_{\ell,\mathbf c}\mathfrak S_{\ell,\mathbf c}
 \ll1
\]
uniformly in $\mathbf c$. If \eqref{eq:small-coefficients} fails,
\eqref{eq:global} bounds the count and its proposed main term by
$O(\mathcal B^\gamma)$. Choosing
\[
 D\ge\max\{s,\delta/\iota^2\}
\]
absorbs this bound in the error term of \eqref{eq:box}.
For bounded $X_*$, the same conclusion follows from
\eqref{eq:global}, after enlarging the implied constant.

For a sign matrix
$\boldsymbol\varsigma=(\varsigma_{i,j})
 \in\{\pm1\}^{\ell(n+1)}$,
define the coefficient vector $\mathbf c(\boldsymbol\varsigma)$ by
\[
 c_j(\boldsymbol\varsigma)
 =
 c_j\left(\prod_{i=1}^{\ell}\varsigma_{i,j}\right)^d.
\]
Then
\begin{equation}\label{eq:C}
 \mathfrak C_{\ell,\mathbf c}
 =
 \sum_{\boldsymbol\varsigma\in\{\pm1\}^{\ell(n+1)}}
 \mathfrak J_{\ell,\mathbf c(\boldsymbol\varsigma)}
 \mathfrak S_{\ell,\mathbf c(\boldsymbol\varsigma)}
\end{equation}
gives \eqref{eq:box}, with
$0\le\mathfrak C_{\ell,\mathbf c}\ll1$.
Taking common constants over the finitely many $\ell\le k$
completes the proof.
\end{proof}

\section{Passage to the product height}\label{sec:hyperbola}

\begin{proof}[Proof of Theorem~\ref{thm:main}]
For $\mathbf h=(h_1,\ldots,h_k)\in\N^k$, define
\[
 \Theta(\mathbf h)=
 \#\left\{
 (\mathbf x_1,\ldots,\mathbf x_k)\in\mathcal R^k:
 \begin{array}{l}
 P_X(\mathbf x_1,\ldots,\mathbf x_k)=0,\\
 \|\mathbf x_i\|_\infty=h_i\quad(1\le i\le k)
 \end{array}
 \right\}.
\]
With componentwise vector inequalities, we have
\begin{equation}\label{eq:hyperbola}
 N(B)=2^{-k}\sum_{h_1\cdots h_k\le B}\Theta(\mathbf h),
 \qquad
 \sum_{\mathbf h\le\mathbf X}\Theta(\mathbf h)
 =M_{k,\mathbf a}(\mathbf X).
\end{equation}
Proposition~\ref{prop:box} gives
$\mathfrak C=\mathfrak C_{k,\mathbf a}$ and Property~(I) of
\cite[Theorem~2.1]{BlomerBruedern}.

For Property~(II), fix $1\le r<k$ and
$\mathbf b=(b_1,\ldots,b_r)\in\N^r$.
For rows $\mathbf x_i\in\mathcal R$ with
$\|\mathbf x_i\|_\infty=b_i$, define
\[
 c_j(\mathbf x_1,\ldots,\mathbf x_r)
 =a_j\prod_{i=1}^r x_{i,j}^d\quad\text{and}\quad
 C_r(\mathbf b)
 =
 \sum_{\substack{\mathbf x_i\in\mathcal R\\
 \|\mathbf x_i\|_\infty=b_i\ (1\le i\le r)}}
 \mathfrak C_{k-r,\mathbf c(\mathbf x_1,\ldots,\mathbf x_r)}.
\]
All $c_j$ are nonzero, and
\[
 \begin{aligned}
 1+\|\mathbf c(\mathbf x_1,\ldots,\mathbf x_r)\|_\infty
 &\ll_{\mathbf a}\|\mathbf b\|_\infty^{dr},\\
 \#\{(\mathbf x_1,\ldots,\mathbf x_r)\in\mathcal R^r:
       \|\mathbf x_i\|_\infty=b_i\}
 &\ll\|\mathbf b\|_\infty^{r(n+1)},\\
 0\le C_r(\mathbf b)&\ll\|\mathbf b\|_\infty^{r(n+1)}.
 \end{aligned}
\]
For $\mathbf Y=(Y_{r+1},\ldots,Y_k)\in[1,\infty)^{k-r}$
and $\mathbf h'=(h_{r+1},\ldots,h_k)\in\N^{k-r}$,
Proposition~\ref{prop:box} yields
\begin{equation*}
 \sum_{\mathbf h'\le\mathbf Y}\Theta(\mathbf b,\mathbf h')
 =
 C_r(\mathbf b)\left(\prod_{i=r+1}^kY_i\right)^\gamma
+
 O_{\mathbf a}\!\left(
 \|\mathbf b\|_\infty^{(k-1)(n+1+dD)}
 \left(\prod_{i=r+1}^kY_i\right)^\gamma
 (\min_{i>r}Y_i)^{-\delta}
 \right).
\end{equation*}
This holds for all $\mathbf b$, hence in the required range
$\|\mathbf b\|_\infty\le\prod_{i>r}Y_i$.
For every permutation $\pi_{\mathrm{row}}$ of $\{1,\ldots,k\}$,
\[
 \Theta\ge0,\qquad
 \Theta(h_{\pi_{\mathrm{row}}(1)},\ldots,h_{\pi_{\mathrm{row}}(k)})
 =\Theta(h_1,\ldots,h_k).
\]
Thus Property~(III) holds for the singleton family $\{\Theta\}$.

After decreasing $\delta$ to satisfy
$0<\delta<\min\{1,\gamma\}$, the cited theorem applies with
family bound $1+\mathfrak C$, partial-sum exponent
$(k-1)(n+1+dD)$ and range exponent $1$.
For $k\ge2$, it gives
\[
 \begin{aligned}
 \sum_{h_1\cdots h_k\le B}\Theta(\mathbf h)
 &=
 B^\gamma\left(
 \frac{\mathfrak C\gamma^{k-1}}{(k-1)!}(\log B)^{k-1}
 +P_0(\log B)\right)
 +O(B^{\gamma-\eta}),
 \end{aligned}
\]
where $\eta>0$ and $P_0\in\R[T]$ has degree at most $k-2$.
Equation \eqref{eq:hyperbola} proves
\eqref{eq:main}--\eqref{eq:leading}.
For $k=1$, Proposition~\ref{prop:box} gives the result with
$P(T)=\mathfrak C/2$.
\end{proof}

\begin{proof}[Proof of Corollary~\ref{cor:positive-uniform}]
For $B\ge1$, let $N_{\mathrm{pow}}(B)$ count rational points on
\[
 \sum_{j=0}^n a_j\prod_{i=1}^k u_{i,j}^{dm}=0
 \quad\text{in }(\PP^n_{\Q})^k
\]
with all coordinates nonzero and
$\prod_i\|\mathbf u_i\|_\infty\le B^{1/m}$, where
$\mathbf u_i=(u_{i,0},\ldots,u_{i,n})$ is a primitive integral
representative of its row.
Condition \eqref{eq:equal-range} implies $n\ge2s_0(dm)$.
By \eqref{eq:classical-moment}, this is at least the least
admissible even moment in \cite[(1.3)]{BlomerBruedern}.
Their Theorem~1.1 therefore applies in degree $dm$.
Its height parameter is $B^\gamma$, since
\[
 \left(\prod_i\|\mathbf u_i\|_\infty\right)^{n+1-dm}
 \le (B^{1/m})^{n+1-dm}=B^\gamma.
\]
The assumed local solubility of \eqref{eq:positive-germ} gives
a positive leading constant in that theorem, hence
\begin{equation*}
 N_{\mathrm{pow}}(B)\gg B^\gamma(\log B)^{k-1}.
\end{equation*}

Consider the coordinatewise power map
\[
 \Phi_m:
 \bigl((u_{i,0}:\cdots:u_{i,n})\bigr)_{i=1}^k
 \longmapsto
 \bigl((u_{i,0}^{m}:\cdots:u_{i,n}^{m})\bigr)_{i=1}^k.
\]
It is well defined on projective rows and maps the preceding
hypersurface into $X$. For primitive integral rows,
\[
 \begin{gathered}
 \gcd(u_{i,0}^{m},\ldots,u_{i,n}^{m})
 =\gcd(u_{i,0},\ldots,u_{i,n})^m=1,\\
 v_p(u_{i,j}^m)=m\,v_p(u_{i,j}),\qquad
 H_L(\Phi_m(\mathbf u_1,\ldots,\mathbf u_k))
 =\left(\prod_i\|\mathbf u_i\|_\infty\right)^m.
 \end{gathered}
\]
Thus every image point is counted by $N(B)$.
Each fibre on the open set of nonzero coordinates has at most
$m^{kn}$ points: after normalizing $u_{i,0}=1$ in each row,
each of the remaining $kn$ coordinate ratios satisfies an
equation of degree $m$. Consequently,
\[
 N(B)\ge m^{-kn}N_{\mathrm{pow}}(B)
 \gg B^\gamma(\log B)^{k-1}.
\]
Theorem~\ref{thm:main} has a polynomial of degree at most $k-1$.
The last lower bound forces its coefficient of degree $k-1$
to be positive. Equation~\eqref{eq:leading} then gives
$\mathfrak C>0$ and proves \eqref{eq:positive-main}.
Finally, if $\sum_j a_j=0$, the vector $(1,\ldots,1)$ is a
nontrivial rational solution of \eqref{eq:positive-germ},
and hence a solution over every required completion.
\end{proof}

\section{The coordinate compactification}\label{sec:geometry}

Let $H_i$ denote the hyperplane divisor class from the $i$-th
factor of $Y$, and also its restriction to $X$. Define
\[
 D_{i,j}=X\cap\{x_{i,j}=0\},
 \qquad
 \Delta=\sum_{i=1}^k\sum_{j=0}^n
 \left(1-\frac1{m_j}\right)D_{i,j}.
\]
Write $\Pic$ for the group of line bundles, $\Cl$ for the Weil
divisor class group, $N^1(\,\cdot\,)_{\R}$ for Cartier divisor
classes modulo numerical equivalence with real coefficients,
and $\overline{\Eff}$ for the closed cone generated by effective
divisor classes. In this section, $\sim$ and $\sim_{\Q}$ denote
linear and rational linear equivalence.
Let $\overline{\Q}$ be an algebraic closure of $\Q$.

\begin{proposition}\label{prop:geometry}
The variety $X$ is geometrically integral, normal, and locally
factorial. Each $D_{i,j}$ is a geometrically integral effective
Cartier divisor. Over both $\Q$ and $\overline{\Q}$,
\begin{equation}\label{eq:cones}
 \Pic(X)=\Cl(X)=\bigoplus_{i=1}^k\Z H_i,\quad
 N^1(X)_{\R}=\bigoplus_{i=1}^k\R H_i
 \quad\text{and}\quad
 \overline{\Eff}(X)=\sum_{i=1}^k\R_{\ge0}H_i,
\end{equation}
where base change is understood in the second field.
Write $\Sing$ for the singular locus. For $k=1$, $X$ is smooth.
For $k\ge2$, its geometric singular locus is
\begin{equation}\label{eq:singular}
 \Sing(X_{\overline{\Q}})
 =
 \left\{
 (\mathbf x_1,\ldots,\mathbf x_k)\in Y_{\overline{\Q}}:
 \prod_{i=1}^k x_{i,j}=0\quad(0\le j\le n)
 \right\},\quad
 \operatorname{codim}_X\Sing(X)=n.
\end{equation}
\end{proposition}

\begin{proof}
By \eqref{eq:numerical},
\[
 \frac{n+1}{2}
 \ge\sum_{j=0}^n\frac1{m_j}>3d\ge6,
 \qquad n\ge12.
\]
Work first over $\overline{\Q}$, and let $\Gm$ denote the
multiplicative algebraic group. On the coordinate torus put
\[
 y_j=\prod_{i=1}^k\frac{x_{i,j}}{x_{i,0}}
 \qquad(1\le j\le n).
\]
The coordinatewise multiplication map is split, so
\[
 X\cap(\Gm^n)^k
 \simeq
 \left\{
 a_0+\sum_{j=1}^n a_jy_j^d=0
 \right\}
 \times\Gm^{(k-1)n}.
\]
The first factor is a nonempty open subset of a smooth diagonal
hypersurface in $\PP^n$, hence integral: distinct positive-degree
components would intersect and make that projective hypersurface
singular. Every component of the Cartier hypersurface has codimension one.
No coordinate hyperplane is a component, since $P_X$ restricts to
a nonzero polynomial there. Hence the displayed open subset meets
every component. The hypersurface is Cohen--Macaulay and generically
reduced, so it is reduced.
Consequently $X$ is geometrically integral.

The open part of $D_{i,j}$ on which all other coordinates are
nonzero is a split torus product with the diagonal hypersurface
defined by the remaining $n$ monomials. The latter is geometrically
integral, since $n-1\ge2$. No further coordinate hyperplane is a
component. The same Cohen--Macaulay argument therefore proves that
$D_{i,j}$ is geometrically integral. Its nonzero coordinate section
on the integral variety $X$ is a nonzerodivisor, so $D_{i,j}$ is Cartier.

The Jacobian criterion gives
\[
 \frac{\partial P_X}{\partial x_{i,j}}
 =
 da_jx_{i,j}^{d-1}\prod_{h\ne i}x_{h,j}^d.
\]
All derivatives vanish precisely when each column contains a zero.
For $k=1$ this is impossible. For $k\ge2$, the largest such
coordinate strata impose one zero per column, distributed among
at least two rows. They have codimension $n+1$ in $Y$ and
codimension $n$ in $X$, proving \eqref{eq:singular}.
As a hypersurface in a smooth variety, $X$ is a local complete
intersection; its singular locus has codimension at least four.
Thus Serre's normality criterion and the factoriality criterion for
complete intersections apply:
\[
 \begin{gathered}
 X\text{ is Cohen--Macaulay and regular in codimension one}
 \ \Longrightarrow\ X\text{ is normal},\\
 X\text{ is regular in codimension at most three}
 \ \Longrightarrow\ X\text{ is locally factorial}.
 \end{gathered}
\]
See \cite[Tag~031S]{Stacks} and
\cite[Exp.~XI, Cor.~3.14]{GrothendieckRaynaud}.

For sheaf cohomology $H^h$ in degree $h$ and integers
$t_1,\ldots,t_k$, projective-space cohomology and K\"unneth give
\[
 H^h(Y,\mathcal O_Y(t_1,\ldots,t_k))=0
 \qquad(1\le h\le3);
\]
see \cite[Tags~01XS, 0BEC]{Stacks}. For every integer $b\ge1$,
write $\mathcal O_X(-bX)=\mathcal O_Y(-bX)|_X$. The exact sequence
\[
 0\longrightarrow\mathcal O_Y(-(b+1)X)
 \longrightarrow\mathcal O_Y(-bX)
 \longrightarrow\mathcal O_X(-bX)
 \longrightarrow0
\]
therefore implies
\[
 H^1(X,\mathcal O_X(-bX))
 =H^2(X,\mathcal O_X(-bX))=0.
\]
The ample divisor $X$ is cut out by a regular section.
The smooth variety $Y$ has depth at least two at closed points;
its local rings at closed points outside $X$ are regular of
dimension at least four, hence parafactorial.
Grothendieck--Lefschetz now gives
\[
 \Pic(Y)\xrightarrow{\sim}\Pic(X)
 \;
 \text{\cite[Exp.~XII, Cor.~3.6]{GrothendieckRaynaud}}.
\]
Numerical independence of the restricted generators follows from
the intersection numbers
\[
 \left(H_j\cdot H_i^{n-2}\prod_{h\ne i}H_h^n\right)_X
 =
 \begin{cases}
 d,&j=i,\\
 0,&j\ne i,
 \end{cases}
\]
computed in $Y$ using $[X]=d\sum_iH_i$.

For $\mathbf e=(e_1,\ldots,e_k)\in\Z^k$, let
$\mathbf1=(1,\ldots,1)\in\Z^k$ and
$\mathcal O_X(\mathbf e)=\mathcal O_Y(\mathbf e)|_X$.
The restriction sequence
\[
 0\longrightarrow\mathcal O_Y(\mathbf e-d\mathbf1)
 \longrightarrow\mathcal O_Y(\mathbf e)
 \longrightarrow\mathcal O_X(\mathbf e)
 \longrightarrow0
\]
and the vanishing of its first cohomology give
\[
 H^0(Y,\mathcal O_Y(\mathbf e))
 \twoheadrightarrow
 H^0(X,\mathcal O_X(\mathbf e)).
\]
Hence
\[
 H^0(X,\mathcal O_X(\mathbf e))\ne0
 \quad\Longrightarrow\quad
 e_i\ge0\quad(1\le i\le k).
\]
Every effective Weil divisor is Cartier, while $D_{i,j}$ is
effective with class $H_i$. This proves \eqref{eq:cones}.
All the arguments apply over $\Q$ as well as over $\overline{\Q}$.
\end{proof}

\subsection{The coordinate intersection condition}

Let $\mathcal X$ be the closure of $X$ in $(\PP^n_{\Z})^k$, and set
$\mathcal D_{i,j}
 =\mathcal X\cap\{x_{i,j}=0\}.$
Geometric integrality, $\gcd(a_0,\ldots,a_n)=1$, and Gauss's lemma
show that $\mathcal X$ is integral. Thus each $\mathcal D_{i,j}$
is an effective Cartier divisor. At finitely many bad primes,
$\mathcal D_{i,j}$ can have vertical components and need not be the
flat closure of its generic fibre. The local conditions below are
defined using these specified coordinate divisors.

For a primitive row $\mathbf x_i$, its local intersection
multiplicity with $\mathcal D_{i,j}$ is
\[
 v_p(x_{i,j})-\min_hv_p(x_{i,h})
 =v_p(x_{i,j}).
\]
Indeed, one trivializes the coordinate line bundle at a
$p$-adic unit coordinate. Consequently the conditions counted
in \eqref{eq:count} are exactly
\[
 \text{local multiplicity along }\mathcal D_{i,j}
 \in\{0\}\cup\{m_j,m_j+1,\ldots\}
 \qquad\text{for every }p,i,j.
\]

\subsection{Numerical invariants}

Let $K_X$ be a canonical divisor. Define the numerical threshold
on this normal coordinate model by
\[
 a_{\mathrm{coord}}
 =
 \inf\left\{
 t\in\R:
 [K_X+\Delta+tL]\in\overline{\Eff}(X)
 \right\}.
\]
Define $b_{\mathrm{coord}}$ as the codimension, in $N^1(X)_{\R}$,
of the smallest supported face of $\overline{\Eff}(X)$ containing
$[K_X+\Delta+a_{\mathrm{coord}}L]$.
A supported face is the intersection of the cone with the kernel
of a linear functional nonnegative on the cone.

\begin{proposition}\label{prop:ab}
One has
\[
 K_X+\Delta\sim_{\Q}-\gamma L,
 \qquad
 a_{\mathrm{coord}}=\gamma,
 \qquad
 b_{\mathrm{coord}}=k.
\]
\end{proposition}

\begin{proof}
Adjunction and $D_{i,j}\sim H_i$ give
\[
 K_X
 \sim(d-n-1)\sum_{i=1}^kH_i,\quad
 \Delta
 \sim_{\Q}
 \left(n+1-\sum_{j=0}^n\frac1{m_j}\right)
 \sum_{i=1}^kH_i,\quad
 K_X+\Delta
 \sim_{\Q}
 -\gamma\sum_{i=1}^kH_i
 =-\gamma L.
\]
By \eqref{eq:cones},
\[
 [K_X+\Delta+tL]\in\overline{\Eff}(X)
 \iff
 (t-\gamma)\sum_iH_i\in\sum_i\R_{\ge0}H_i
 \iff t\ge\gamma.
\]
At $t=\gamma$ the class is zero; its smallest supported face
is $\{0\}$, of codimension $k$.
\end{proof}

\begin{corollary}\label{cor:log-height}
Give $-(K_X+\Delta)$ the induced rational line bundle metric
constructed below; its height is $H_L^\gamma$.
Let $N_{\log}(B)$ count the same points with this height at most $B$.
Then
\[
 N_{\log}(B)
 =
 N(B^{1/\gamma})
 =
 B\,P(\gamma^{-1}\log B)
 +O(B^{1-\eta/\gamma}).
\]
If $\mathfrak C>0$, then
\[
 N_{\log}(B)
 \sim
 \frac{\mathfrak C}{2^k(k-1)!}
 B(\log B)^{k-1}.
\]
\end{corollary}

\begin{proof}
Put $M_{\mathrm{den}}=\operatorname{lcm}(m_0,\ldots,m_n)$.
Proposition~\ref{prop:ab} gives
\[
 \mathcal O_X\bigl(-M_{\mathrm{den}}(K_X+\Delta)\bigr)
 \simeq L^{\otimes M_{\mathrm{den}}\gamma},
 \qquad M_{\mathrm{den}}\gamma\in\Z_{>0}.
\]
Transport the tensor-power metric through this isomorphism and
take its $M_{\mathrm{den}}$-th root. Then apply Theorem~\ref{thm:main}.
\end{proof}

\begin{remark}
When $\mathfrak C>0$, the powers in \eqref{eq:main} are
\[
 B^{a_{\mathrm{coord}}}
 (\log B)^{b_{\mathrm{coord}}-1}.
\]
The quantities $a_{\mathrm{coord}}$ and $b_{\mathrm{coord}}$
are computed on the specified normal pair $(X,\Delta)$.
Their agreement with the counting exponents is a numerical
comparison with the Campana--Manin prediction \cite{PSTVA}
on this coordinate model. For $k\ge2$, $X$ is singular,
and the integral model need not be regular.
We do not establish that its local conditions coincide with
Campana conditions on a smooth resolution, nor do we identify
the leading constant with a conjectural adelic constant.
Corollary~\ref{cor:positive-uniform} makes the leading term
nonzero in the stated equal-index cases; it does not change
the scope of this geometric comparison.
\end{remark}

\subsection*{Acknowledgements}

\begingroup
\microtypesetup{protrusion=false,expansion=false}

This work is supported by the National Natural Science Foundation of China
(Grant Nos.\ 12571002, 12501007 and 12526407), Young Elite Scientists
Sponsorship Program by Henan Association for Science and Technology
(Grant No.\ 2026HYTP001), High-level Talent Research Start-up Project
Funding of Henan Academy of Sciences (Grant Nos.\ 241819033, 252019083 and
242019104) and High-level Achievement Award and Cultivation Project Funding
of Henan Academy of Sciences (Grant Nos.\ 20262319007, 20262319001 and
20262319003).

\par
\endgroup

\subsection*{AI Declaration}
ChatGPT 6.0 is used to polish the presentation and check the errors. The author is
responsible for verifying all statements, proofs and references
in this manuscript.

\medskip
\noindent\begin{minipage}{\textwidth}
\small
\textsc{\paperaffiliation}\par
\textit{E-mail address:}\ \texttt{\paperemail}
\end{minipage}

\end{document}